\documentclass[12pt]{article}
\usepackage{mathrsfs}
\usepackage{epic,eepic,epsf,epsfig}
\usepackage{amsfonts,srcltx,mathrsfs}
\usepackage{multirow}
\usepackage{amsmath}
\usepackage{amssymb}
\usepackage{amsbsy}
\usepackage{graphicx}
\usepackage{amsfonts}%,srcltx}
\usepackage{color}
\usepackage{setspace}

\newtheorem{lem}{Lemma}[section]%
\newtheorem{theorem}[lem]{Theorem}%
\newtheorem{cor}[lem]{Corollary}%

\def\nd{\mathrel{\bigm|\kern-.7em/}}

\def\f{\noindent}

\def\P\GammaL{\hbox{\rm P\GammaL}}

\def\mod{\hbox{\rm mod }}

\begin{document}
\title{Spectral radius and connected regular factors of graphs}

\footnotetext{* Corresponding author}
\footnotetext{E-mails: 13021531326@163.com; zhangwq@pku.edu.cn}

\author{Xinying Tang, Wenqian Zhang*\\
{\small School of Mathematics and Statistics, Shandong University of Technology}\\
{\small Zibo, Shandong 255000, P.R. China}}
\date{}
\maketitle

\begin{abstract}
Let $k\geq2$ and $n\geq k+1$ be two integers with $kn\equiv0(\mod2)$. A connected $k$-factor of a graph is a connected $k$-regular spanning  subgraph. Clearly, a connected 2-factor is a Hamilton cycle. For a graph  $G$  of order $n$ and minimum degree at least $k$, let  $\rho(G)$ denote its spectral radius.  In this paper, we give a sharp lower bound of $\rho(G)$ to guarantee that $G$ contains connected $k$-factors when $k\geq3$ and $n\geq\max\left\{3k^{2}+10k,500\right\}$. 

\bigskip

\f {\bf Keywords:} spectral radius; adjacency matrix; connected $k$-factor; $[a,b]$-factor; minimum degree.

\end{abstract}

\baselineskip 17 pt

\section{Introduction}

All graphs considered in this paper are finite, undirected and simple. We first introduce some elementary notations. Let $G$ be a graph. Let $V(G)$ and $E(G)$ denote its vertex set and edge set, respectively. Let $\overline{G}$ denote the complement of $G$. For a vertex $u$, let $d_{G}(u)$ denote its degree in $G$. For a subset $B\subseteq V(G)$, let $G[B]$ denote the subgraph induced by $B$, and let $G-B=G[V(G)-B]$. For any two graphs $G_{1}$ and $G_{2}$, let  $G_{1}\vee G_{2}$ and $G_{1}\cup G_{2}$ denote the join and disjoint union of them, respectively.  For a positive integer $n$, let $K_{n}$  be the complete graph of order $n$.

 Let $G$ be  a graph of order $n$. The {\em spectral radius} $\rho(G)$ of $G$ is the largest eigenvalue of its  adjacency matrix. 
By the Perron-Frobenius theorem, $\rho(G)$ has a non-negative eigenvector. A non-negative eigenvector corresponding to $\rho(G)$ is called a {\em Perron vector} of $G$. Moreover, if $G$ is connected, any Perron vector of $G$ is positive. For more study on graph eigenvalues, one may refer to \cite{BH}.

Let $G$ be a graph. An {\em $[a,b]$-factor} of $G$ is a spanning subgraph with degrees between $a$ and $b$.  Recently, the spectral radius conditions for graphs to contain $[a,b]$-factors were extensively studied (for example, see \cite{CS,CFL,FL,FLL2,FLZ,HL,HLY,JXL,LXO,O,TZ,WS}). Moreover, many researchers (in the references) proposed the question of spectral conditions for graphs to contain connected $[a,b]$-factors. Clearly, a connected $2$-factor is a Hamilton cycle. The spectral radius conditions for graphs to contain Hamilton cycles are also extensively studied
 (for example, see \cite{Bene,FV,FLL,LLT,LSX,LN,NG,ZBWL,ZBWL2}). In this paper, we study the spectral radius and connected $k$-factors of graphs, where $k\geq3$. Clearly, a graph of order $n$ with a connected $k$-factor must have minimum degree at least $k$ and satisfy $kn\equiv0(\mod2)$.

\begin{theorem}\label{main theo}
Assume that $k\geq3,kn\equiv0~(\mod2)$ and $n\geq\max\left\{3k^{2}+10k,500\right\}$. Let $G$ be a connected graph of order $n$ and  minimum degree at least $k$. If $$\rho(G)\geq\rho\left(K_{k}\vee\left(\overline{K_{k}}\cup K_{n-2k}\right)\right),$$
 then $G$ contains connected $k$-factors unless $G=K_{k}\vee\left(\overline{K_{k}}\cup K_{n-2k}\right)$.
\end{theorem}

The rest of the paper is organized as follows. In Section 2, we will include (or give) some lemmas. In Section 3, we will give the proof of Theorem \ref{main theo}.

\section{Preliminaries}

 To prove the main result of this paper, we first include (or give) several lemmas. The following lemma is taken from \cite{BH}.

\begin{lem}{\rm (\cite{BH})}\label{subgraph}
If $H$ is a subgraph of a connected graph $G$, then $\rho(H)\leq\rho(G)$, with equality if and only if $H=G$.
\end{lem}

The following lemma is given in \cite{Zh}.

\begin{lem}{\rm (\cite{Zh})}\label{eigenvector trans}
Let $G$ be a connected graph with Perron vector $\mathbf{x}=(x_{w})_{w\in V(G)}$. Let $u_{1}v_{1},u_{2}v_{2},\ldots,u_{s}v_{s}$ be $s\geq1$ edges of $G$, and let $a_{1}b_{1},a_{2}b_{2},\ldots,a_{t}b_{t}$ be $t\geq1$ non-edges of $G$. Let $G'$ be the graph obtained from $G$ by deleting the edges $u_{i}v_{i}$ for $1\leq i\leq s$, and adding the edges $a_{i}b_{i}$ for $1\leq i\leq t$. If $\sum_{1\leq i\leq s}x_{u_{i}}x_{v_{i}}\leq\sum_{1\leq i\leq t}x_{a_{i}}x_{b_{i}}$, and the vertex $a_{1}$ is not incident with the edges $u_{i}v_{i}$ for $1\leq i\leq s$, then $\rho(G')>\rho(G)$.
\end{lem}

The following lemma can be found in \cite{HSF}.

\begin{lem}{\rm (\cite{HSF})}\label{general bound}
For a graph
$G$ of order $n$ with $m$ edges and minimum degree $\delta(G)\geq\delta$,
we have $\rho(G)\leq \frac{\delta-1}{2}+\sqrt{2m-n\delta+\frac{(\delta+1)^{2}}{4}}$.
\end{lem}

\begin{lem}\label{Hkr compare}
For integers $0\leq s\leq k-1$ and $n\geq2k+1$, let $H_{n,k,s}=K_{k-s}\vee(N_{k,s}\cup K_{n-2k+s})$, where $N_{k,s}$ is an $s$-regular graph of order $k$. Then $\rho(H_{n,k,r})<\rho(H_{n,k,0})$ for any $1\leq r\leq k-1$.
\end{lem}

\f{\bf Proof:} Let $\mathbf{x}$ be a Perron vector of $H_{n,k,r}$. By its symmetry, we can let $x_{u}=b$ for any $u\in V(K_{k-r})$, $x_{u}=c$ for any $u\in V(K_{n-2k+r})$. Suppose that $a$ is largest value of $x_{u}$  with $u\in V(N_{k,r})$.
Using the characteristic equations, we have $\rho a\leq ra+(k-r)b$, implying $a\leq\frac{(k-r)b}{\rho-r}$.
And $\rho c= (k-r)b+(n-2k+r-1)c$, implying $c=\frac{(k-r)b}{\rho-r-n+2k+1}$. It follows that $c\geq a$ as $n\geq2k+1$. Clearly, $H_{n,k,0}$ is obtained from $H_{n,k,r}$ by deleting $\frac{kr}{2}$ edges inside $V(N_{k,r})$, and adding $kr$ edges between $V(N_{k,r})$ and $V(K_{n-2k+r})$. By Lemma \ref{eigenvector trans}, we have $\rho(H_{n,k,r})<\rho(H_{n,k,0})$. \hfill$\Box$

\medskip

 The following is a well-known result of Erd\H{o}s and Gallai (1960) (for proof see \cite{Tu}).

\begin{lem}{\rm (Erd\H{o}s and Gallai, 1960)}\label{degree-exist}
Let $d_{1}\geq d_{2}\geq\cdots\geq d_{n}\geq0$ be integers with $\sum_{1\leq i\leq n}d_{i}$ even. If $$\sum_{1\leq i\leq k}d_{i}\leq k(k-1)+\sum_{k+1\leq i\leq n}\min\left\{d_{i},k\right\}$$
 for any $1\leq k\leq n$, then there is a simple graph realizes the degree sequence.
\end{lem}

\begin{cor}\label{cor1}
Let $\Delta=d_{1}\geq d_{2}\geq\cdots\geq d_{n}\geq0$ be integers with $\sum_{1\leq i\leq n}d_{i}$ even.  If $d_{\Delta+1}=\Delta$, then there is a simple graph realizes the degree sequence.
\end{cor}

\f{\bf Proof:} By Lemma \ref{degree-exist},  we need only to show 
$$\sum_{1\leq i\leq k}d_{i}\leq k(k-1)+\sum_{k+1\leq i\leq n}\min\left\{d_{i},k\right\}$$
 for any $1\leq k\leq n$.
Clearly, it holds for $\Delta+1\leq k\leq n$ as $d_{1}=\Delta$. When $1\leq k\leq\Delta$, using $d_{\Delta+1}=\Delta$ we have
$\sum_{1\leq i\leq k}d_{i}=k\Delta$, and 
$$k(k-1)+\sum_{k+1\leq i\leq n}\min\left\{d_{i},k\right\}\geq k(k-1)+k(\Delta-k+1)=k\Delta.$$
Then the above inequality follows. \hfill$\Box$

\begin{cor}\label{cor2}
Let $\Delta=d_{1}\geq d_{2}\geq\cdots\geq d_{n}\geq2$ be integers with $\sum_{1\leq i\leq n}d_{i}$ even.  If $d_{\Delta-1}=\Delta$ and $n+1-\Delta>\frac{n}{2}$, then there is a connected simple graph realizes the degree sequence.
\end{cor}

\f{\bf Proof:} For any $1\leq i\leq n$, set $d'_{i}=d_{i}-2$. Clearly, $\Delta-2=d'_{1}\geq d'_{2}\geq\cdots\geq d'_{n}\geq0$ and $\sum_{1\leq i\leq n}d'_{i}$ is even. Since $d'_{\Delta-1}=\Delta-2$, by Corollary \ref{cor1}, $K_{n}$ has a factor $F$ which has degree sequence $d'_{1}, d'_{2},..., d'_{n}$. Let $H$ be the graph obtained from $K_{n}$ by deleting the edges of $F$. Since $n+1-\Delta>\frac{n}{2}$ (implying $n\geq3$), we see that the minimum degree of $H$ is at least $\frac{n}{2}$. Thus, $H$ has a Hamilton cycle $Q$ (using the result in \cite{Dirac}). The disjoint union of edges of $F$ and $Q$ induces a connected graph with degree sequence $d_{1}, d_{2},..., d_{n}$, as desired. \hfill$\Box$

\section{Proof of Theorem \ref{main theo}}

To prove Theorem \ref{main theo},  we need first to show a useful lemma.

\begin{lem}\label{uv lemma}
For integer $k\geq3$, let $G$ be a graph of  order $n$. Let $uv$ be a non-edge of $G$ with $d_{G}(u)+d_{G}(v)\geq(1+\frac{1}{k})n+2k-4$. Then  $G+uv$ has a connected $k$-factor if and  only if $G$ does.
\end{lem}

\f{\bf Proof:} Clearly, if $G$ has a connected $k$-factor, then $G+uv$ also has one. Now we assume that $G+uv$ has a connected $k$-factor. We will prove that $G$ also has one.
 Let $F$ be a connected  $k$-factor of $G+uv$. Then $F$ must contain $uv$ as an edge,  otherwise $F$ will be a connected $k$-factor of $G$, as desired. We have the following two cases.
 
 \medskip
 
 \f{\bf Case 1.} $F-uv$ has two components.
 
 \medskip
 
Let $F_{1}$ and $F_{2}$ be the two components of $F-uv$. Assume that $u\in F_{1},v\in F_{2}$ without loss of generality. Let $u_{1},...,u_{k-1}$ be the $k-1$  neighbors of $u$ in $F_{1}$. Let $W$ be the set of neighbors in $V(F_{1})$ of $v$ in the graph $G$. Thus, $v$ has  $|W|$ neighbors in $V(F_{1})$. Note that $u\notin W$. For any $w\in W$, recall $vw$ is an edge of $G$. Clearly, $w$ has $k$ neighbors in $V(F_{1})$. Let $w_{1}$ be a neighbor of $w$ in $F_{1}$. Now we color the edge $ww_{1}$ by red, if any one of the following three properties holds:\\
$(i)$ $w_{1}\in\left\{u_{1},...,u_{k-1}\right\}$;\\
$(ii)$ $F_{1}-ww_{1}$ is connected;\\
$(iii)$ $F_{1}-ww_{1}$ is not connected and $u,w_{1}$ are in the different components of $F_{1}-ww_{1}$.\\
We do this for any edge of $F_{1}$ incident with some vertex in $W$.

For each $w\in W$, one may find that there are at least $k-1$ edges incident with $w$ in $F_{1}$ which are colored. If $ww_{1}$ is colored and $w_{1}\notin\left\{u_{1},...,u_{k-1}\right\}$, we must have that $u$ is not  adjacent to $w_{1}$ in $G$. In fact, if $u$ is adjacent to $w_{1}$ in $G$,  then we can obtain a connected $k$-factor by adding the edges $vw$ and $uw_{1}$, and deleting the edge $ww_{1}$. Hence, for each colored edge $w'w$ of $F_{1}$ with $w\in W$,  either in $w'\in\left\{u_{1},...,u_{k-1}\right\}$, or $w'$ is not adjacent to $u$. Let $U$ be the set of vertices of $F_{1}$ which have red edges between it and some vertex in $W$. Clearly, $u\notin U$. Then $u$ is not adjacent to the vertices of $U-\left\{u_{1},...,u_{k-1}\right\}$ in $G$. Since each vertex in $W$ is incident with at least $k-1$ red edges, we have $|U|\geq\frac{k-1}{k}|W|$. Thus, $u$ has at most $|V(F_{1})|-1-|U-\left\{u_{1},...,u_{k-1}\right\}|\leq|V(F_{1})|-1-\frac{k-1}{k}|W|+(k-1)$ neighbors in $V(F_{1})$. Therefore, the sum of numbers of neighbors in $V(F_{1})$ of $u$ and $v$, is at most 
$|W|+|V(F_{1})|-1-\frac{k-1}{k}|W|+(k-1)=|V(F_{1})|+\frac{1}{k}|W|+(k-2)
\leq|V(F_{1})|+\frac{1}{k}(|V(F_{1})|-1)+(k-2)$. Similarly, we can show that  the sum of numbers of neighbors in $V(F_{2})$ of $u$ and $v$, is at most 
$|V(F_{2})|+\frac{1}{k}(|V(F_{2})|-1)+(k-2)$. Hence,
$d_{G}(u)+d_{G}(v)\leq n+\frac{1}{k}(n-2)+2(k-2)<(1+\frac{1}{k})n+2k-4,$ a contradiction.

\medskip

  \f{\bf Case 2.} $F-uv$ is connected.
 
 \medskip
 
Set $F'=F-uv$. Recall that $F'$ is connected. Let $u_{1},...,u_{k-1}$ denote the neighbors of $u$ in $F'$. Let $v_{1},...,v_{k-1}$ denote the neighbors of $v$ in $F'$. Note that it may happen that $u_{i}=v_{j}$ for some $1\leq i,j\leq k-1$. Let $S=V(F')-\left\{u,v,v_{1},...,v_{k-1}\right\}$.  For any neighbor $w\in S$ of $v$ in the graph $G$, $w$ has at least $k-1$
 neighbors in $V(F')-\left\{u,v\right\}$, each of which is either in $\left\{u_{1},...,u_{k-1}\right\}$, or not adjacent to $u$ in $G$. This can be shown using a similar way to the Case 1. Moreover, if $x$ denotes the number of neighbors in $S$ of $v$  in the graph $G$, then $u$ has at least $\frac{k-1}{k}x-(k-1)$ non-neighbors in $V(F')-\left\{u,v,u_{1},...,u_{k-1}\right\}$ in $G$.  It follows that
 $d_{G}(u)\leq (k-1)+(n-(k+1))-[\frac{k-1}{k}x-(k-1)]=n+k-3-\frac{k-1}{k}x$. Note that $d_{G}(v)=x+(k-1)$.
 Thus, noting $x\leq |S|=n-(k+1)$, we have $d_{G}(u)+d_{G}(v)\leq n+k-3-\frac{k-1}{k}x+ x+(k-1)=n+2k-4+\frac{1}{k}x\leq(1+\frac{1}{k})n+2k-4-\frac{k+1}{k}$, a contradiction.
\hfill$\Box$

\medskip

Now we are ready to prove Theorem \ref{main theo}.

\medskip

\f{\bf Proof of Theorem \ref{main theo}.} Recall $\rho(G)\geq\rho\left(K_{k}\vee\left(\overline{K_{k}}\cup K_{n-2k}\right)\right)$. Assume that $G\neq K_{k}\vee\left(\overline{K_{k}}\cup K_{n-2k}\right)$. It suffices to find a connected $k$-factor in $G$. Suppose that $G$ has no connected $k$-factor.  We will obtain a contradiction as follows. Without loss of generality, assume that $G$ has the maximum spectral radius among the graphs satisfying these conditions but without connected $k$-factors.

Since $K_{k}\vee\left(\overline{K_{k}}\cup K_{n-2k}\right)$ contains $K_{n-k}$ as a proper subgraph, we have 
$$\rho(K_{k}\vee\left(\overline{K_{k}}\cup K_{n-2k}\right))>\rho(K_{n-k})=n-1-k$$
 by Lemma \ref{subgraph}. Then $\rho(G)>n-1-k$. Let $e(G)=|E(G)|$.
 By Lemma \ref{general bound}, we have
 $$\rho(G)\leq\frac{k-1}{2}+\sqrt{2e(G)-kn+\frac{(k+1)^{2}}{4}}.$$
Noting that $\rho(G)>n-k-1$, we obtain that
$$2e(G)>n^{2}-(2k+1)n+2k^{2}+k.$$

Let $W=\left\{u|d_{G}(u)\geq\frac{1}{2}(1+\frac{1}{k})n+k-2\right\}$.  We claim that $G[W]$ is a complete graph. In fact, if $u,v\in W$ are not adjacent in $G$, then $G+uv$ contains no connected $k$-factor. Otherwise, $G$ also contains a connected $k$-factor by Lemma \ref{uv lemma} as $d_{G}(u)+d_{G}(v)\geq(1+\frac{1}{k})n+2k-4$. But $\rho(G+uv)>\rho(G)$ by Lemma \ref{subgraph}, a contradiction to the choice of $G$. Hence, we showed that $G[W]$ is a complete graph.

By the definition of $W$, we have
$$2e(G)\leq(n-1)|W|+(\frac{1}{2}(1+\frac{1}{k})n+k-2)(n-|W|).$$
Thus, $$|W|>\frac{\frac{kn^{2}}{2}-3nk^{2}+kn+2k^{3}-\frac{n^{2}}{2}+
k^{2}}{\frac{kn}{2}-k^{2}-\frac{n}{2}+k}.$$
 Let $W'\supseteq W$ be the set of maximum size such that $G[W']$ is a clique. Then
$$|W'|>\frac{\frac{kn^{2}}{2}-3nk^{2}+kn+2k^{3}-\frac{n^{2}}{2}+
k^{2}}{\frac{kn}{2}-k^{2}-\frac{n}{2}+k}.$$
For convenience, we still denote $W'$ by $W$. Let $U=V(G)-W$. By the choice of $G$ and Lemma \ref{uv lemma}, we see that any two non-adjacent vertices of $G$ has degree sum less than $(1+\frac{1}{k})n+2k-4$.  Note that each vertex in $U$ has at least one non-neighbor in $W$ (as $|W|$ is maximum), and each vertex in $W$ has degree at least $|W|-1$. Thus, $d_{G}(u)<(1+\frac{1}{k})n+2k-4-|W|+1$ for any $u\in U$.
It follows that
 $$e(G)\leq(n-|W|)((1+\frac{1}{k})n+2k-4-|W|+1)+\frac{1}{2}|W|(|W|-1).$$
Define
$$f(x)=\frac{3}{2}x^{2}-(\frac{n}{k}+2k+2n-\frac{5}{2})x+(1+\frac{1}{k})n^{2}+2kn-3n.$$
Since
$$(n-|W|)((1+\frac{1}{k})n+2k-4-|W|+1)+\frac{1}{2}|W|(|W|-1)= f(|W|),$$
we have $$e(G)\leq f(|W|).$$

Now we show $|W|\geq n-k-1$. Suppose that $|W|\leq n-k-2$.
The symmetric axis of $f(x)$ is 
$$x=(\frac{2}{3}+\frac{1}{3k})n+\frac{2}{3}k-\frac{5}{6}=x_{0},$$
and
$$2x_{0}-(n-k-2)=(\frac{1}{3}+\frac{2}{3k})n+\frac{7}{3}k+\frac{1}{3}.$$ 
By a calculation, $$\frac{\frac{kn^{2}}{2}-3nk^{2}+kn+2k^{3}-\frac{n^{2}}{2}+
k^{2}}{\frac{kn}{2}-k^{2}-\frac{n}{2}+k}\geq(\frac{1}{3}+\frac{2}{3k})n+\frac{7}{3}k+\frac{1}{3}$$
is equivalent to
$$2(k-1)^{2}n^{2}-k(23k^{2}-14k+3)n+26k^{4}-6k^{3}-2k^{2}\geq0.$$
This expression increases for $n\geq3k^{2}+10k$. 
In fact, its symmetric axis is $x=\frac{k(23k^{2}-14k+3)}{4(k-1)^{2}}\leq3k^{2}+10k$ (i.e., $12k^{3}-7k^{2}-54k+37\geq0$) for any $k\geq3$.
Its value at  $n=3k^{2}+10k$ is $18k^{6}+15k^{5}-184k^{4}-155k^{3}+168k^{2}>0$
 for  $k\geq4$. When $k=3$ and $n\geq500$, it becomes $8n^{2}-504n+1926>0$.
Thus, 
$$|W|>2x_{0}-(n-k-2).$$
It follows that 
$$f(x)\leq f(n-k-2)=\frac{n^{2}}{2}-kn-\frac{3n}{2}+\frac{2n}{k}+\frac{7}{2}k^{2}+\frac{15}{2}k+1$$ for any $|W|\leq x\leq n-k-2$. In particular, $$f(|W|)\leq f(n-k-2)=\frac{n^{2}}{2}-kn-\frac{3n}{2}+\frac{2n}{k}+\frac{7}{2}k^{2}+\frac{15}{2}k+1.$$
Recall $e(G)\leq f(|W|)$ and $2e(G)>n^{2}-(2k+1)n+2k^{2}+k$. 
It follows that
$$5k^{2}+14k-2n+\frac{4n}{k}+2>0.$$
But this is impossible, since $n\geq3k^{2}+10k$ for $k\geq11$, and $n\geq500$ for $ 3\leq k\leq10$.
Hence, we proved $|W|\geq n-k-1$.

We can let $|W|=n-k-1$. Otherwise we can choose a subset with size of $W$. Then $|U|=k+1$.
Let $y\in U$ have maximum degree among the vertices in $U$. We claim that $d_{G}(y)\geq\frac{7}{2}k+4$. Otherwise, 
$$e(G)\leq(k+1)(\frac{7}{2}k+4)+\frac{1}{2}(n-k-1)(n-k-2),$$
 which is contradictive to
$2e(G)>n^{2}-(2k+1)n+2k^{2}+k$. Hence, 
$$d_{G}(y)\geq\frac{7}{2}k+4.$$
Let $U_{0}=U-\left\{y\right\}$. Then $V(G)$ is partitioned in $U_{0},\left\{y\right\}$ and $W$.

\medskip

\f{\bf Claim 1.} There is a subgraph $F$, in which each vertex in $U_{0}$ has degree $k$, and each edge is incident with some vertex in $U_{0}$. Moreover, each component of $F$ has a vertex in $V(G)-U_{0}$ of degree at most $k-1$.

\medskip

\f{\bf Proof of Claim 1.} 
We can construct such a subgraph $F$ as follows. In fact, $G[U_{0}]$ has degree at most $k-1$. We can obtain a graph $F_{1}$ by adding certain edges between $U_{0}$ and $V(G)-U_{0}$, such that in $F_{1}$, each vertex in $U_{0}$ has degree $k$. Clearly, each component of $F_{1}$ contains at least one vertex in $V(G)-U_{0}$. 
If each vertex in $V(F_{1})-U_{0}$ has degree less than $k$, then Claim 1 follows. 
If there is some  $v\in V(F_{1}))-U_{0}$ has degree $k$ in $F_{1}$, then $F_{1}$ is connected. If there is some vertex in $V(F_{1})-U_{0}$ has degree less than $k$ in $F_{1}$, then Claim 1 follows.
It remains to consider that all vertices $v\in V(F_{1})-U_{0}$ have degree $k$ in $F_{1}$.
 Then there is some  edge $uv'$ of $G$, where  $u\in U$ and $v'\notin V(F_{1})$. Otherwise, $G=H_{n,k,r}$ for some $0\leq r\leq k-1$, which is impossible by Lemma \ref{Hkr compare}. Now let $F_{2}$ be the graph obtained from $F_{1}$ by deleting $uv$ and adding $uv'$. Clearly, $F_{2}$ is the desired graph, since $v'\in V(G)-U_{0}$ has degree $1$ in $F_{2}$. \hfill$\Box$

\medskip

Let $F_{2}$ be the graph satisfying the conditions in Claim 1. Clearly, $F_{2}$ has at most $\frac{k^{2}}{k-1}\leq k+2$ vertices of degree at least $k-1$ in $V(G)-U_{0}$. Recall $d_{G}(y)\geq\frac{7}{2}k+4$. Thus we can connect $y$ to $k-d_{F_{2}}(y)$ neighbors in $W$, which  have degree at most $k-2$ in $F_{2}$. The resulting graph is denoted by $F_{3}$. Recall $U=U_{0} \cup\left\{y\right\}$. In $F_{3}$,  each vertex in $U$ has degree $k$, and each edge is incident with some vertex in $U$. Moreover, each component of $F_{3}$ has at least one vertex in $W$ of degree at most $k-1$ in $F_{3}$.

Recall that $G[W]$ is a clique. Let $W_{0}$ be the subset of $W$, in which each vertex has degree at least $k-1$ in $F_{3}$. Clearly, $|W_{0}|\leq\frac{k(k+1)}{k-1}\leq k+3$. Since $|V(F_{3})\cap W|\leq k(k+1)$ and $n\geq3k^{2}+10k$, we can find $|W_{0}|$ vertices in $W-V(F_{3})$. Connect the vertices of degree $k-1$ in $W_{0}$ in $F_{3}$ to (some of) these vertices in $W-V(F_{3})$ by a matching. The resulting graph is denoted by $F_{4}$. In $F_{4}$, each vertex in $W_{0}\cup U$ has degree $k$, and each vertex in $W-W_{0}$ has degree at most $k-2$. Moreover, each component of $F_{4}$ has a vertex in $W-W_{0}$. 

Recall that $G[W-W_{0}]$ is a complete graph of order least $n-(k+1)-(k+3)=n-2k-4$. Let $h=|W-W_{0}|\geq n-2k-4$. For each vertex $w\in W-W_{0}$,  we let $d_{w}=k-d_{F_{4}}(w)$, where $d_{F_{4}}(w)=0$ if $w\notin V(F_{4})$. Then we obtain a sequence of $h$ integers: $2\leq d_{w}\leq k$, where $w\in W-W_{0}$.  Clearly, the conditions of Corollary \ref{cor2} are satisfied for this sequence. Then there is a connected spanning subgraph of $K_{h}$, say $Q$, such that $Q$ realizes this degree sequence. Number the vertices of $Q$ properly. We can assume  that $d_{Q}(w)=d_{w}$ for any $w\in W-W_{0}$. Then, the edges of $F_{4}$ and $Q$ induce a connected $k$-factor of $G$, as desired.
\hfill$\Box$

\medskip

\medskip

\f{\bf Data availability statement}

\medskip

There is no associated data.

\medskip

\f{\bf Declaration of Interest Statement}

\medskip

There is no conflict of interest.

\end{document}